\documentclass[11pt]{amsart} 
\usepackage{amssymb,amsmath,latexsym,enumerate,graphicx,bbm,mathptmx,microtype,cite,ifthen,color}
\allowdisplaybreaks
\usepackage{cmbright}

\newtheorem{theorem}{Theorem} 
\newtheorem{corollary}[theorem]{Corollary}

\newtheorem{lemma}[theorem]{Lemma}

\newtheorem{exam}{Example}

\newtheorem*{rem}{Remarks}

\newcommand\commentout[1]{}
\newcommand\Def[1]{{\bf #1}}

\newcommand\fl[1]{\left\lfloor {#1} \right\rfloor} 
\newcommand\saw[1]{\left(\!\left( #1 \right)\!\right)}

\newcommand\chap{\operatorname{chap}} 
\newcommand\ehr{\operatorname{ehr}}

\newcommand\poly{\mathsf{P}}

\newcommand\ZZ{\mathbb{Z}}
\newcommand\QQ{\mathbb{Q}}
\newcommand\RR{\mathbb{R}}

\newcommand\cS{\mathcal{S}}

\newcommand\be{\mathbf{e}}
\newcommand\bm{\mathbf{m}}
\newcommand\bv{\mathbf{v}}
\newcommand\bw{\mathbf{w}}
\newcommand\bx{\mathbf{x}}

\newcommand\bzero{\mathbf{0}}

\makeatletter 
\newtheorem*{rep@theorem}{\rep@title}\newcommand{\newreptheorem}[2]{%
\newenvironment{rep#1}[1]{%
\def\rep@title{\bf #2 \ref{##1}}%
\begin{rep@theorem}}%
{\end{rep@theorem}}}
\makeatother
\newreptheorem{theorem}{Theorem}

\begin{document}

\title{Chapoton's $q$-Ehrhart Polynomials and Their Dedekind Sums}

\author{Matthias Beck}
\email{mattbeck@sfsu.edu}

\author{Florence Lam}
\email{felam@ucdavis.edu}


\begin{abstract}
The Dedekind sum famously appears in Ehrhart polynomials, i.e., lattice-point counting formulas for dilates of
polytopes. We derive analogous formulas for Chapoton's $q$-Ehrhart polynomials, where now instead of counting lattice
points in $t \poly$, we compute $\sum_{ \bm \in t \poly \cap \mathbb{Z}^d} q^{ \lambda(\bm) }$ for a fixed integral form
$\lambda: \ZZ^d \to \ZZ$; this sum turns out to be a polynomial in the $q$-integer $[t]_q$ with coefficients in $\ZZ(q)$. 
Our formulas contain $q$-versions of the Berndt sum, and we derive reciprocity theorems for these sums as a byproduct of
the Chapoton polynomials.
\end{abstract}



\thanks{
AI tools were used only for computational purposes. All proofs and all the writing were done with human intelligence.
}

\date{15 December 2026}

\maketitle


\section{Introduction}

While studying the transformation properties of what is now called the Dedekind $\eta$-function,  
Richard Dedekind, in the 1880's \cite{dedekind}, naturally arrived at the following arithmetic function:
Let $ \saw x $ be the sawtooth function defined by
  \[ \saw{x} := \left\{ \begin{array}{cl} \{ x \} - \frac{ 1 }{ 2 } & \mbox{ if }
 x \not\in \ZZ \, , \\
                                                                            0                         & \mbox{ if }
 x \in \ZZ \, . \end{array} \right. \]
Here $ \{ x \} = x - \fl x $ denotes the fractional part of $x$. 
For $a, b \in \ZZ_{ >0 }$, we define the \Def{Dedekind sum} as
  \[
  s(a,b) \, := \sum_{ k \bmod b } \saw{ \frac{ ka }{ b } } \saw{ \frac{ k }{ b } } . \]
The Dedekind sum and its generalizations have since intrigued mathematicians from various areas such as analytic \cite{almkvist,dedekind,dieterdedekind} and algebraic number theory \cite{meyerdedekind,solomondedsum}, topology \cite{hirzebruchzagier,meyersczech,zagier}, algebraic \cite{brionvergne,pommersheim,urzua} and combinatorial geometry \cite{ccd,mordell}, and algorithmic complexity \cite{knuth}. 
The famous reciprocity law for the Dedekind sum is as old as the sum itself: 

\begin{theorem}[Dedekind]\label{dedreclaw}
If $a,b \in \ZZ_{ >0 } $ are coprime then
  \[ s (a,b) + s (b,a) \, = \, - \frac{1}{4} + \frac{1}{12} \left( \frac{ a }{ b } + \frac{ 1 }{ ab } + \frac{ b }{ a }
 \right) . \]
\end{theorem}

By means of the discrete Fourier series of the sawtooth function (see, for example, \cite[p.~14]{grosswald}),
it is not hard to write the Dedekind sum in terms of cotangents when $a$ and $b$ are coprime:
  \begin{equation}\label{dedcot} s(a,b) \, = \, \frac{ 1 }{ 4b } \sum_{ k=1 }^{ b-1 } \cot \frac{ \pi k a }{ b } \cot \frac{ \pi k }{ b }\, .  \end{equation}

Bruce Bernd carried out the analogous study of transformation formulas for the classical theta function~\cite[Theorem~4.1]{berndtsums}. The role of the Dedekind sum is now taken by the \Def{Berndt sum}
\begin{equation}\label{eq:berndtsum}
  \cS(a,b) \, := \, \sum_{ j=1 }^{ b } (-1)^{ j+1 + \lfloor \frac{ aj }{ b } \rfloor } .
\end{equation}
It satisfies the following reciprocity law~\cite[Theorem~4.2]{berndtsums} (see also~\cite{apostolvuberndtsums}).

\begin{theorem}[Berndt]\label{berndtreclaw}
If $a,b \in \ZZ_{ >0 } $ are coprime with $a+b$ odd, then
\[
  \cS(a,b) + \cS(b,a) \, = \, 3 \, .
\]
\end{theorem}

While Berndt sums are not as well studied as Dedekind sums, they nevertheless give rise to interesting open
problems~\cite{berndtbhatmeyerxiezaharescu}.

Mordell~\cite{mordell} was the first to realize that Dedekind sums play a role in lattice-point enumeration; namely, he
considered the tetrahedron
  \begin{equation}\label{mordelltetdef} \Delta \, := \, \left\{ (x,y,z) \in \RR_{ \ge 0 }^3 : \, \frac x a + \frac y b + \frac z c \le 1 \right\} , \end{equation}
with vertices $ (0, 0, 0) $, $ (a,0,0) $, $(0,b,0)$, and $(0,0,c)$, where $a,b,c$ are positive integers, and proved that
one can compute the number of integer lattice points in $\Delta$ via three Dedekind sums.
His formula can be extended to the \Def{Ehrhart polynomial} of a \Def{lattice polytope} $\Delta \subset \RR^d$ (i.e., the convex hull of finitely many points in $\ZZ^d$), defined via \[
\ehr_\Delta(t) \, := \, \left|t \Delta \cap \ZZ^d \right| \] for $t \in \ZZ_{ >0 }$~\cite{ehrhartpolynomial}. Ehrhart
polynomials enjoy numerous applications in various mathematical fields (see, e.g.,~\cite{ccd}). 
The Ehrhart polynomial for Mordell's tetrahedron goes back to Pommersheim~\cite{pommersheim}, who proved the following.

\begin{theorem}[Mordell--Pommersheim]\label{mordelltetthm}
Let $\Delta$ be given by~\eqref{mordelltetdef} with $a$, $b$, and $c$ pairwise relatively prime. Then
\begin{align*}
  \ehr_\Delta ( t )
  \, &= \, \frac{ abc }{ 6 } \, t^3 + \frac{ ab+ac+bc+1 }{ 4 } \, t^2 \\
     &\qquad {} + \left( \frac 3 4 + \frac{ a+b+c }{ 4 } +
\frac{ 1 }{ 12 } \left( \frac{ bc }{ a } + \frac{ ca }{ b } + \frac{ ab }{ c } + \frac{ 1 }{ abc } \right)
  - s \left( bc, a \right) - s \left( ca, b \right) - s \left( ab, c \right) \right) t + 1 \, . 
\end{align*}
\end{theorem}

This formula generalizes to Ehrhart polynomials of the higher-dimensional versions~\eqref{eq:deltadefmult} of $\Delta$ (see, e.g.,~\cite{tetrahed,diazrobins}), in which higher-dimensional Dedekind sums~\cite{zagier} make their appearance.

Much more recent developments in lattice-point enumeration witnessed Chapoton's~\cite{chapoton} introduction and study of
\[
  \ehr_\poly^\lambda(q,t) \, := \sum_{ \bm \in t \poly \cap \mathbb{Z}^d} q^{ \lambda(\bm) }
\]
where $\poly \subset \RR^d$ is a lattice polytope and $\lambda: \ZZ^d \to \ZZ$ is a fixed integral form.\footnote{
Raman Sanyal coined the charming term \Def{Ehrhart tomography} for the study of $\ehr_\poly^\lambda(q,t)$.
} 
Naturally, for $q=1$ we recover the Ehrhart polynomial
of $\poly$, but the algebraic structure of $\ehr_\poly^\lambda(q,t)$ is a priori not clear.
Chapoton realized it as follows.
We define, as usual, $[t]_q := \frac{ q^t - 1 }{ q-1 }$ and 
we call two vertices $\bv, \bw$ of $\poly$ \Def{adjacent} if they form an edge of $\poly$.
We say that $\lambda$ is \Def{generic and positive with respect to} $\poly$ if $\lambda(\bv) \ne
\lambda(\bw)$ whenever $\bv$ and $\bw$ are adjacent vertices, and $\lambda(\bv) \ge 0$ for any
vertex~$\bv$.

\begin{theorem}[Chapoton]\label{thm:chapoton}
If $\poly$ is a lattice polytope and $\lambda$ is an integral form that is generic and positive with
respect to $\poly$, then there exists a polynomial $\chap_\poly^\lambda(q,x) \in \QQ(q)[x]$ such
that \[ \chap_\poly^\lambda \left(q, [t]_q \right) \, = \, \ehr_\poly^\lambda(q,t) \] for all positive integers $t$.
The degree of $\chap_\poly^\lambda(q,x)$ is $m := \max \{ \lambda(\bv) : \, \bv \text{
\rm vertex of } \poly \}$, and all the poles of the coefficients of $\chap_\poly^\lambda(q,x)$
are roots of unity of order~$\le m$.
\end{theorem}

So the $q$-Ehrhart polynomial $\ehr_\poly^\lambda(q,t)$ (naturally) contains more information than $\ehr_\poly(t)$ but still retains some
polynomial structure (as opposed to, say, the multigraded Hilbert series of the cone over~$\poly$). Chapoton polynomials
have been applied, e.g., to poset enumeration invariants~\cite{kimsong,kimstanton} and graph coloring~\cite{qchromatic}.

Our motivating question is how Theorem~\ref{mordelltetthm} can be generalized to the $q$-Ehrhart polynomial setting.


\section{Main Results}

Our main technical result is as follows.

\begin{theorem}\label{thm:maingeneral}
Let $a_1, a_2, \dots, a_d$ be positive integers,
\begin{equation}\label{eq:deltadefmult}
  \Delta \, := \, \left\{ \bx \in \RR_{ \ge 0 }^d : \, \frac{ x_1 }{ a_1 } + \frac{ x_2 }{ a_2 } + \dots + \frac{ x_d }{ a_d } \le 1 \right\} ,
\end{equation}
$A := a_1 a_2 \cdots a_d$, $A_j := \frac{ A }{ a_j }$, and 
$\lambda = (\lambda_1, \dots, \lambda_d)$ be an integral form with $\lambda_j > 0$ and $\lambda_j a_j \ne \lambda_k a_k$
for all $j \ne k$.
Then
\[
  \chap_\Delta^\lambda(q,x) \, = \, \prod_{ j=1 }^d \frac{ 1 }{ 1 - q^{ \lambda_j } } + \sum_{ j=1 }^d \frac{ \left(
(q-1)x + 1 \right)^{ \lambda_j a_j } }{ A_j } \sum_{ k=0 }^{ A_j - 1 } \frac{ 1 }{ \left( 1 - q^{ - \frac{ \lambda_j }{ A_j } } e^{ \frac{ 2 \pi i k }{ A_j } } \right) \prod_{ n \neq j } \left( 1 - q^{ \lambda_n - \frac{ \lambda_j a_j }{ a_n } } e^{ \frac{ 2 \pi i k a_j }{ a_n } } \right) } \, .
\]
\end{theorem}

A few remarks are in order. First, the conditions for $\lambda$ stem from the conditions in Theorem~\ref{thm:chapoton}
for the existence of the Chapoton polynomial: the vertices of $\Delta$ are $\bzero$ and $a_j \be_j$, where $\be_j$
denotes a standard unit vector, and the edge directions are $a_j \be_j$ and $a_j \be_j - a_k \be_k$. Second, we point
out the related fact that, unlike in Theorem~\ref{mordelltetthm}, there are no conditions on the integers $a_1, a_2,
\dots, a_d$. Third, we remark that the fractional powers of $q$ in
\[
  \frac 1 { A_j } \sum_{ k=0 }^{ A_j - 1 } \frac{ 1 }{ \left( 1 - q^{ - \frac{ \lambda_j }{ A_j } } e^{ \frac{
2 \pi i k }{ A_j } } \right) \prod_{ n \neq j } \left( 1 - q^{ \lambda_n - \frac{ \lambda_j a_j }{ a_n } } e^{ \frac{ 2
\pi i k a_j }{ a_n } } \right) } \, ,
\]
simplify to a rational function in $q$ due to the sum, as promised by Theorem~\ref{thm:chapoton}; see
Lemma~\ref{lem:dedrewritegendim} below for an explicit formula for this rational function.
We think of it as a $q$-analogue of the Dedekind sum, and indeed, for $d=2$, $a_1 = a$, and $a_2 = b$, the above
expression becomes (for $j=1$)
\begin{equation}\label{eq:firstqdedekind}
  \frac 1 b \sum_{ k=0 }^{ b-1 } \frac{ 1 }{ \left( 1 - q^{ - \frac{ \lambda_1 }{ b } } e^{ \frac{ 2 \pi i k }{ b } } \right) \left( 1 - q^{ \lambda_2 - \frac{ \lambda_1 a }{ b } } e^{ \frac{ 2 \pi i k a }{ b } } \right) } \, .
\end{equation}
In order to allow $q \to 1$, we need to combine the $k=0$ term above with other terms in $\chap_\Delta^\lambda(q,x)$,
but the remaining sum equals~\eqref{dedcot} (assuming $a$ and $b$ are coprime) up to constant factors and shifts.
On the other hand, we can rephrase~\eqref{eq:firstqdedekind} as follows.

\begin{lemma}\label{lem:dedrewrite}
Let $a, b, \lambda_1, \lambda_2$ be positive integers with $\lambda_1 a \ne \lambda_2 b$, and let $g := \gcd(a,b)$. Then
\[
  \frac 1 b \sum_{ k=0 }^{ b-1 } \frac{ 1 }{ \left( 1 - q^{ - \frac{ \lambda_1 }{ b } } e^{ \frac{ 2 \pi i k }{ b } } \right) \left( 1 - q^{ \lambda_2 - \frac{ \lambda_1 a }{ b } } e^{ \frac{ 2 \pi i k a }{ b } } \right) } 
  \, = \, \frac{ \sum_{ j=0 }^{ \frac b g - 1 } q^{ \lambda_2 j - \lambda_1 \lceil \frac{ aj }{ b } \rceil } }{ \left(
1 - q^{ -\lambda_1 } \right) \left( 1 - q^{ \frac{b \lambda_2 - a \lambda_1} g } \right) } \, .
\]
\end{lemma}

(We will prove both Theorem~\ref{thm:maingeneral} and Lemma~\ref{lem:dedrewrite} in Section~\ref{sec:proof} below.)
The numerator on the right is reminiscent of the Berndt sum.
This movtivates our defintion of the \Def{$q$-Berndt sum}
\[
  \cS(a, b, \lambda_1, \lambda_2, q) \, := \sum_{ j=0 }^{ \frac{ b }{ \gcd(a, b) } - 1 } q^{ \lambda_2 j - \lambda_1 \lceil \frac{ aj }{ b } \rceil } .
\]
The Berndt sum~\eqref{eq:berndtsum} is the special case $\cS(a, b, 1, 1, -1)$ for $a, b$ coprime and $a+b$ odd.
(We remark that our definition is very different from and not equivalent to the one in~\cite{simsekqhardyberndt}.)
 
An immediate corollary of Theorem~\ref{thm:maingeneral} follows from the fact that the constant term of any Chapoton
polynomial equals one~\cite{beckkunze}.

\begin{corollary}
Let $a_1, a_2, \dots, a_d, \lambda_1, \lambda_2, \dots, \lambda_d$ be positive integers with $\lambda_j a_j \ne \lambda_k a_k$ for all $j \ne k$.
Then
\[
  \sum_{ j=1 }^{ d } \frac 1 { A_j } \sum_{ k=0 }^{ A_j - 1 } \frac{ 1 }{ \left( 1 - q^{ - \frac{ \lambda_j }{ A_j } } e^{ \frac{ 2 \pi i k
}{ A_j } } \right) \prod_{ n \neq j } \left( 1 - q^{ \lambda_n - \frac{ \lambda_j a_j }{ a_n } } e^{ \frac{ 2 \pi i k
a_j }{ a_n } } \right) } \, = \, 1 - \prod_{ j=1 }^d \frac{ 1 }{ 1 - q^{ \lambda_j } } \, .
\]
\end{corollary}

We may interpret this identity as a $q$-analogue of (higher-dimensional versions of) the reciprocity law for Dedekind
sums (Theorem~\ref{dedreclaw}). In fact, the latter can be similarly derived from the constant terms of (regular) Ehrhart
polynomials~\cite[Theorem~8.4]{ccd}.
The special case $d=2$ gives a reciprocity theorem for $q$-Berndt sums:

\begin{corollary}
Let $a, b, \lambda_1, \lambda_2$ be positive integers with $\lambda_1 a \ne \lambda_2 b$, and let $g := \gcd(a,b)$.
Then
\[
  \frac{ \cS(a, b, \lambda_1, \lambda_2, q) }{ \left( 1 - q^{ -\lambda_1 } \right) \left( 1 - q^{ \frac{b \lambda_2 - a \lambda_1} g } \right) }
  + \frac{ \cS( b, a, \lambda_2, \lambda_1, q) }{ \left( 1 - q^{ -\lambda_2 } \right) \left( 1 - q^{ \frac{ a \lambda_1 - b \lambda_2 } g } \right) }
  \, = \, 1 - \frac{ 1 }{ \left( 1 - q^{ \lambda_1 } \right) \left( 1 - q^{ \lambda_2 } \right)  } \, .
\]
\end{corollary}

Theorem~\ref{berndtreclaw} is the special case $\lambda_1 = \lambda_2 = g = 1$ and $a+b$ odd.


\section{Proofs}\label{sec:proof}

\begin{proof}[Proof of Theorem~\ref{thm:maingeneral}]
We follow the generating-function philosophy for Ehrhart polynomials introduced in~\cite{tetrahed}.
Note that
\begin{align*}
  \ehr_\Delta(t)
  \, &= \, \left| \left\{ \bm \in \ZZ_{ \ge 0 }^d : \, \frac{ m_1 }{ a_1 } + \frac{ m_2 }{ a_2 } + \dots + \frac{ m_d }{ a_d } \le t \right\} \right| \\
     &= \, \left| \left\{ \bm \in \ZZ_{ \ge 0 }^{ d+1 } : \, A_1 m_1 + A_2 m_2 + \dots + A_d m_d + m_{ d+1 } = tA
\right\} \right|
\end{align*}
equals the coefficient of $z^{ tA }$ in the rational generating function
\[
  \frac{ 1 }{ \left( 1 - z^{ A_1 } \right) \left( 1 - z^{ A_2 } \right) \cdots \left( 1 - z^{ A_d } \right) \left( 1 - z \right) }  \, .
\]
More generally, 
\[
  \ehr_\Delta^\lambda(q,t) \, = \sum_{ \bm \in t \Delta \cap \mathbb{Z}^d} q^{ \lambda_1 m_1 + \dots + \lambda_d m_d }
\]
equals the coefficient of $z^{ tA }$ in
\[
  \frac{ 1 }{ \left( 1 - q^{ \lambda_1 } z^{ A_1 } \right) \left( 1 - q^{ \lambda_2 } z^{ A_2 } \right) \cdots \left( 1 - q^{ \lambda_d } z^{ A_d } \right) \left( 1 - z \right) }  \, ,
\]
that is, the constant term (in $z$) of the function
\[
  f(q, z) \, := \, \frac{ 1 }{ \prod_{ j=1 }^d \left( 1 - q^{ \lambda_j } z^{ A_j } \right) \left( 1 - z \right) z^{ At } }  \, .
\]
Note that the conditions in our theorem imply that all nonzero poles of $f(q,z)$ are simple.
To compute the constant term of $f(q,z)$, we expand into partial fractions:
\[
  f(q, z) \, = \, \sum_{ j=1 }^d \frac{ \alpha_j(q, z) }{ 1 - q^{ \lambda_j } z^{ A_j } } + \frac{ \beta }{ 1-z } +
\sum_{ j=1 }^{ At } \frac{ \gamma_j }{ z^j } \, .
\]
Here
\[
  \beta \, = \, \lim_{ z \to 1 } \left( 1-z \right) f(q,z) \, = \, \prod_{ j=1 }^d \frac{ 1 }{ 1 - q^{ \lambda_j } } 
\]
and the $\gamma_j$ terms do not contribute to the constant term of $f(q,z)$, and so
\begin{equation}\label{eq:ehrconst}
  \ehr_\Delta^\lambda(q,t) \, = \, \prod_{ j=1 }^d \frac{ 1 }{ 1 - q^{ \lambda_j } } + \sum_{ j=1 }^d \alpha_j(q, 0) \, .
\end{equation}
It remains to compute $\alpha_j(q,z)$ (for $z=0$). This is a polynomial in $z$ of degree less than $A_j$, and so we will determine it by Lagrange interpolation, at the points
\[
  \rho_{ jk } \, := \, q^{ - \frac{ \lambda_j }{ A_j } } e^{ \frac{ 2 \pi i k }{ A_j } } ,
  \qquad 0 \le k < A_j \, ,
\]
which are poles of $f(q,z)$. Thus
\[
  \alpha_j(q, \rho_{ jk })
  \, = \, \lim_{ z \to \rho_{ jk } } \left( 1 - q^{ \lambda_j } z^{ A_j } \right) f(q,z)
  \, = \, \frac{ q^{ \lambda_j a_j t }  }{ \prod_{ n \neq j } \left( 1 - q^{ \lambda_n } \rho_{ jk }^{ A_n } \right) \left( 1 - \rho_{ jk } \right) } 
\]
and
\[
  \alpha_j(q,z)
  \, = \, \sum_{ k=0 }^{ A_j - 1 } \alpha_j(q, \rho_{ jk }) \prod_{ n \neq k } \frac{ z - \rho_{ jn } }{ \rho_{ jk } -
\rho_{ jn } } \, .
\]
We can simplify
\[
  \prod_{ n \neq k } \frac{ - \rho_{ jn } }{ \rho_{ jk } - \rho_{ jn } }
  \, = \, \prod_{ n \neq k } \frac{ - e^{ \frac{ 2 \pi i n }{ A_j } } }{ e^{ \frac{ 2 \pi i k }{ A_j } } - e^{ \frac{ 2 \pi i n }{ A_j } } }
  \, = \, \frac{ 1 }{ \prod_{ n \neq k } \left( 1 - e^{ \frac{ 2 \pi i (k-n) }{ A_j } } \right) }
  \, = \, \frac{ 1 }{ A_j } 
\]
and so
\[
  \alpha_j(q,0)
  \, = \, \frac{ 1 }{ A_j } \sum_{ k=0 }^{ A_j - 1 } \alpha_j(q, \rho_{ jk })
  \, = \, \frac{ 1 }{ A_j } \sum_{ k=0 }^{ A_j - 1 } \frac{ q^{ \lambda_j a_j t }  }{ \left( 1 - \rho_{ jk } \right)
\prod_{ n \neq j } \left( 1 - q^{ \lambda_n } \rho_{ jk }^{ A_n } \right) } \, .
\]
Putting this into~\eqref{eq:ehrconst} and simplifying yields
\[
  \ehr_\Delta^\lambda(q,t) \, = \, \prod_{ j=1 }^d \frac{ 1 }{ 1 - q^{ \lambda_j } } + \sum_{ j=1 }^d \frac{ q^{ \lambda_j a_j t } }{ A_j } \sum_{ k=0 }^{ A_j - 1 } \frac{ 1 }{ \left( 1 - q^{ - \frac{ \lambda_j }{ A_j } } e^{ \frac{
2 \pi i k }{ A_j } } \right) \prod_{ n \neq j } \left( 1 - q^{ \lambda_n - \frac{ \lambda_j a_j }{ a_n } } e^{ \frac{ 2 \pi i k a_j }{ a_n } } \right) } \, .
\]
To go from this to the analogous Chapoton polynomial, we observe that, by definition of~$[t]_q$, 
\[
  q^{ kt } \, = \, \bigl( (q-1) [t]_q + 1 \bigr)^k . \qedhere
\]
\end{proof}

\begin{proof}[Proof of Lemma~\ref{lem:dedrewrite}]
Let $r := q^{ - \frac{ \lambda_1 }{ b } }$, $s := q^{ \lambda_2 - \frac{ \lambda_1 a }{ b } }$, $\omega := e^{ \frac{ 2
\pi i }{ b } }$, and assume $|r|, \, |s| < 1$. Thus
\begin{align*}
  &\frac 1 b \sum_{ k=0 }^{ b-1 } \frac{ 1 }{ \left( 1 - q^{ - \frac{ \lambda_1 }{ b } } e^{ \frac{ 2 \pi i k }{ b } } \right) \left( 1 - q^{ \lambda_2 - \frac{ \lambda_1 a }{ b } } e^{ \frac{ 2 \pi i k a }{ b } } \right) }
  \, = \, \frac 1 b \sum_{ k=0 }^{ b-1 } \frac{ 1 }{ \left( 1 - r \, \omega^k \right) \left( 1 - s \, \omega^{ ka }
\right) } \\
  &\qquad = \, \frac 1 b \sum_{ k=0 }^{ b-1 } \sum_{ m, n \ge 0 } r^m s^n \omega^{ km + kan } 
  \, = \, \frac 1 b \sum_{ m, n \ge 0 } r^m s^n \sum_{ k=0 }^{ b-1 } \omega^{ k(m + an) } 
  \, = \sum_{ { m, n \ge 0 } \atop { b|(m+an) } } r^m s^n .
\end{align*}
Now write $n = j + \frac b g k$ with $0 \le j < \frac b g$. Then the condition $b|(m+an)$ becomes $b|(m+aj)$, and so
\[
  \sum_{ { m, n \ge 0 } \atop { b|(m+an) } } r^m s^n
  \, = \, \frac{ \sum_{ j=0 }^{ \frac b g - 1 } r^{ m_j } s^j }{ \left( 1 - r^b \right) \left( 1 - s^{ \frac b g } \right) } 
\]
where $m_j$ equals the smallest nonnegative integer such that $b|(m_j + aj)$, which is $m_j = b \lceil \frac{ aj }{ b }
\rceil - aj$. With
\[
  r^b = q^{ -\lambda_1 } , \qquad
  s^{ \frac b g } = q^{ \frac{b \lambda_2 - a \lambda_1} g } , \qquad \text{ and } \qquad
  r^{ m_j } s^j = q^{ \lambda_2 j - \lambda_1 \lceil \frac{ aj }{ b } \rceil } ,
\]
we finally obtain 
\[
  \frac 1 b \sum_{ k=0 }^{ b-1 } \frac{ 1 }{ \left( 1 - q^{ - \frac{ \lambda_1 }{ b } } e^{ \frac{ 2 \pi i k }{ b } } \right) \left( 1 - q^{ \lambda_2 - \frac{ \lambda_1 a }{ b } } e^{ \frac{ 2 \pi i k a }{ b } } \right) } 
  \, = \, \frac{ \sum_{ j=0 }^{ \frac b g - 1 } q^{ \lambda_2 j - \lambda_1 \lceil \frac{ aj }{ b } \rceil } }{ \left(
1 - q^{ -\lambda_1 } \right) \left( 1 - q^{ \frac{b \lambda_2 - a \lambda_1} g } \right) } \, . \qedhere
\]
\end{proof}

We can extend this proof to general $d$, which gives rise to the following statement. As the proof has no new
ingredients, we omit it.

\begin{lemma}\label{lem:dedrewritegendim}
Let $a_1, a_2, \dots, a_d, \lambda_1, \lambda_2, \dots, \lambda_d$ be positive integers with $\lambda_n a_n \ne
\lambda_d a_d$ for $1 \le n < d$, and let $g_n := \gcd( a_n, a_d )$.
Then
\[
  \frac 1 { A_d } \sum_{ k=0 }^{ A_d - 1 } \frac{ 1 }{ \left( 1 - q^{ - \frac{ \lambda_d }{ A_d } } e^{ \frac{ 2 \pi i k
}{ A_d } } \right) \prod_{ n=1 }^{ d-1 } \left( 1 - q^{ \lambda_n - \frac{ \lambda_d a_d }{ a_n } } e^{ \frac{ 2 \pi i k a_d }{ a_n } } \right) } 
  \, = \, \frac{ \sum_{ j_1 = 0 }^{ \frac{ a_1 }{ g_1 } } \cdots \sum_{ j_{d-1} = 0 }^{ \frac{ a_{d-1} }{ g_{d-1} } }
q^{ \sum_{ n=1 }^{ d-1 } \lambda_n j_n - \lambda_d m(j_1, \dots, j_{d-1}) } }{ \left( 1 - q^{ - \lambda_d } \right) \prod_{ n=1 }^{ d-1 } \left( 1 - q^{ \frac{ \lambda_n a_n - \lambda_d a_d }{ g_n } } \right) } 
\]
where $m(j_1, \dots, j_{d-1}) := \frac{ 1 }{ A_d } \left( r(j_1, \dots, j_{d-1}) + \sum_{ n=1 }^{ d-1 } A_n j_n \right)$
and $r(j_1, \dots, j_{d-1}) := - \sum_{ n=1 }^{ d-1 } A_n j_n \bmod A_d$. 
\end{lemma}


\bibliographystyle{amsplain}
\bibliography{bib}

\end{document}